\documentclass[11pt,a4paper]{article}
\usepackage{array,booktabs,tabularx}
\usepackage[left=25mm,right=25mm,top=25mm,bottom=25mm,headheight=23pt,headsep=7mm,footskip=12mm]{geometry}
\usepackage[T1]{fontenc}
\usepackage[utf8]{inputenc}
\usepackage{amsmath,amsthm,newtxtext,newtxmath,needspace,xcolor,microtype}
\ifdefined\pdfglyphtounicode
\pdfglyphtounicode{parenleftbig}{0028}
\pdfglyphtounicode{parenrightbig}{0029}
\pdfglyphtounicode{braceleftbig}{007B}
\pdfglyphtounicode{bracerightbig}{007D}
\pdfglyphtounicode{barex}{007C}
\pdfglyphtounicode{parenleftBig}{0028}
\pdfglyphtounicode{parenrightBig}{0029}
\pdfglyphtounicode{parenleftbigg}{0028}
\pdfglyphtounicode{parenrightbigg}{0029}
\pdfglyphtounicode{parenleftBigg}{0028}
\pdfglyphtounicode{parenrightBigg}{0029}
\pdfglyphtounicode{summationtext.1}{2211}
\pdfglyphtounicode{uniontext.1}{22C3}
\pdfglyphtounicode{summationtext}{2211}
\pdfglyphtounicode{uniontext}{22C3}
\fi
\input glyphtounicode
\usepackage{fancyhdr,titlesec}
\colorlet{forest}{black}
\colorlet{ink}{black}
\colorlet{nori}{black}
\colorlet{linegreen}{gray}
\usepackage[unicode,colorlinks=true,allcolors=forest,bookmarksnumbered=true]{hyperref}
\usepackage{bookmark}
\hypersetup{pdftitle={Pointwise Ballistic Transport for One-Dimensional Jacobi Operators},pdfauthor={Cong Chen and Yong Li}}
\allowdisplaybreaks[1]
\newcommand{\shorttitle}{Pointwise Ballistic Transport for Jacobi Operators}
\renewcommand{\headrule}{\hbox to\headwidth{\color{linegreen}\leaders\hrule height .55pt\hfill}}
\fancypagestyle{opening}{\fancyhf{}\fancyfoot[C]{\small\color{forest}\thepage}}
\titleformat{\section}{\Large\bfseries\color{forest}\raggedright}{\thesection}{.65em}{}
\titleformat{\subsection}{\large\bfseries\color{forest}\raggedright}{\thesubsection}{.65em}{}
\titlespacing*{\section}{0pt}{1.2em}{.35em}
\titlespacing*{\subsection}{0pt}{1em}{.35em}
\renewcommand{\sectionmark}[1]{\markboth{Section \thesection}{}}
\newcommand{\R}{{\mathbb R}}
\newcommand{\Z}{{\mathbb Z}}
\newcommand{\N}{{\mathbb N}}
\newcommand{\ac}{\mathrm{ac}}
\newcommand{\norm}[1]{\lVert#1\rVert}
\newcommand{\dd}{\,\mathrm{d}}
\newcommand{\ii}{\mathrm{i}}
\newcommand{\cone}{I_{v,t}}
\newcommand{\osc}{e^{-\ii tE}}
\newcommand{\ev}{e^{-\ii tH}}

\newcommand{\rhoac}{P_{\ac}(H)}
\newcommand{\Var}{\operatorname{Var}}
\newcommand{\eps}{\varepsilon}
\newcommand{\ind}{\mathbf1}
\newcommand{\poly}{\mathcal P}
\newcommand{\Hac}{\mathcal H_{\ac}}
\newcommand{\inner}[2]{\langle #1,#2\rangle}

\newtheoremstyle{clear}{.68em}{.68em}{\normalfont}{}{\bfseries\color{forest}}{.}{.6em}{}
\theoremstyle{clear}
\newtheorem{thm}{Theorem}
\newtheorem{cor}[thm]{Corollary}
\newtheorem{lem}[thm]{Lemma}
\theoremstyle{clear}
\newtheorem{proposition}{Proposition}[section]
\theoremstyle{definition}
\newtheorem{definition}{Definition}[section]
\theoremstyle{definition}
\newtheorem{example}{Example}[section]
\theoremstyle{remark}
\newtheorem{remark}{Remark}[section]
\theoremstyle{clear}
\numberwithin{equation}{section}

\begin{document}\color{ink}

\thispagestyle{opening}
\begin{center}
{\fontsize{20}{24}\selectfont\bfseries Pointwise Ballistic Transport for\\One-Dimensional Jacobi Operators\par}
\vspace{9pt}
{\large Cong Chen\textsuperscript{1}\qquad Yong Li\textsuperscript{1,2}\par}
\vspace{6pt}
{\small\textsuperscript{1}School of Mathematics, Jilin University, 2699 Qianjin Street,\\ Changchun 130012, Jilin, China\par
\textsuperscript{2}Center for Mathematics and Interdisciplinary Sciences,\\ Northeast Normal University, 5268 Renmin Street, Changchun 130024, Jilin, China\par
\vspace{4pt}
\href{mailto:chencong25@mails.jlu.edu.cn}{chencong25@mails.jlu.edu.cn}\par}
\end{center}
\smallskip
\noindent\textbf{Abstract.}\quad We prove a pointwise lower bound on transport for one-dimensional Jacobi operators on the line and the half-line with bounded positive hopping coefficients and arbitrary real diagonal entries. Suppose that the absolutely continuous part of the initial spectral measure has mass $q>0$. For every $0<\eta<q$ there is a speed $v>0$ such that the mass outside $[-v|t|,v|t|]$ is at least $\eta$ for all sufficiently large $|t|$. This bound requires no initial moment condition. Whenever the initial position moment of order $p>0$ is finite, the moment grows comparably to $|t|^p$ and the unaveraged lower transport exponent equals $1$. For discrete Schrödinger operators on the line with a bounded real potential, this answers Problem~2.6.6 of \href{https://doi.org/10.1090/gsm/221}{Damanik and Fillman (2022)}~\cite{DF}. The proof controls projections onto polynomials of degree growing linearly with time. Truncating the real and imaginary parts of a polynomial at a fixed height bounds the resulting total variation by a constant times its degree. The argument requires neither band structure nor a Szegő condition.\par\smallskip
\par

\section{Introduction}

A wave packet can spread in space while its energy distribution remains fixed. By the spectral theorem, a time-independent Hamiltonian acts as multiplication by $E$ in the energy representation. Time evolution then multiplies the initial state by $e^{-\ii tE}$. Since this factor has modulus one, the probability of measuring an energy in any fixed interval stays constant. A basic problem in quantum transport is to infer the rate of spreading from this conserved distribution.

Consider a particle on the integer lattice, initially confined to a few sites near the origin. Its mean position can remain at the origin as the wave packet spreads in both directions. To measure the spread, we use the mean squared distance from the origin. The growth is ballistic if the root mean square distance is comparable to $t$ for all sufficiently large $t$.

\Needspace{6\baselineskip}
Let $H$ be a self-adjoint Hamiltonian on $\ell^2(\Lambda)$, where $\Lambda=\Z$ or $\N_0=\{0,1,\ldots\}$. Fix an initial state $\varphi\in\ell^2(\Lambda)$.
For a Borel set $F\subset\R$, let $\ind_F(H)$ be the corresponding spectral projection and set $\mu_\varphi(F)=\norm{\ind_F(H)\varphi}^2$. Denote by $\rhoac$ the orthogonal projection onto the subspace $\Hac(H)$ of vectors whose spectral measures are absolutely continuous with respect to Lebesgue measure.

The spectral measures of the absolutely continuous and singular components of $\varphi$ sum to $\mu_\varphi$. Thus the absolutely continuous part $\mu_{\varphi,\ac}$ is the spectral measure of $\rhoac\varphi$. For $t\in\R$ and $p>0$, the evolved state, the mass $q=\mu_{\varphi,\ac}(\R)$ and the position moment of order $p$ satisfy
\begin{equation}\label{eq:1-4}
 \varphi_t=\ev\varphi,\qquad q=\norm{\rhoac\varphi}^2,\qquad
 M_p(t)=\sum_{n\in\Lambda}|n|^p|\varphi_t(n)|^2 \quad(p>0).
\end{equation}

\Needspace{6\baselineskip}
\begin{definition}\label{def:beta}
Following Damanik and Fillman~\cite[(1.8.20)]{DF}, we define the \emph{unaveraged lower transport exponent} of $\varphi$ at order $p>0$ by
\begin{equation}\label{beta-definition}
 \beta^-_\varphi(p)=\liminf_{t\to+\infty}\frac{\log(1+M_p(t))}{p\log t}.
\end{equation}
\end{definition}

For the discrete Schrödinger equation on $\Z$ with a bounded real potential, the spectral measure of the initial state describes its energy distribution. Suppose that a nonzero part of this distribution has a density, so that the measure has a nontrivial absolutely continuous component. The Guarneri--Combes--Last estimate~\cite{G,Combes,Last} bounds the average of $M_2(t)$ over $[0,T]$ from below by a positive multiple of $T^2$. If $M_2(0)<\infty$, this estimate and the moment upper bound imply that $\sqrt{M_2(t)}$ is comparable to $t$ along a sequence of times tending to infinity. The estimate alone leaves open whether $\sqrt{M_2(t)}$ could fall below $t^{1-\eps}$ along another such sequence for some fixed $\eps>0$.

The upper and lower transport exponents record the fastest and slowest power-law growth of $(1+M_p(t))^{1/p}$ along sequences of times tending to infinity. For Baire-generic limit-periodic potentials, Damanik, Lukic and Yessen~\cite{DLY} proved that the upper exponent equals $1$ for every nonzero exponentially decaying initial state. Zhang and Zhao~\cite{ZZ} treated analytic one-frequency potentials with irrational frequency. Assuming purely absolutely continuous spectrum for almost every phase, they proved that both exponents equal $1$ for almost every phase and every such initial state.

\Needspace{16\baselineskip}
\hypertarget{problem266}{}
\bookmark[dest=problem266,level=2]{Problem 2.6.6}

In their 2022 monograph, Damanik and Fillman~\mbox{\cite[Problem~2.6.6, p.~179]{DF}} ask about the unaveraged lower exponent for an arbitrary bounded real potential. In their notation the initial state is $\phi$. Its spectral measure may have a singular part alongside its absolutely continuous part $\mu_{\phi,\ac}$.

\par\addvspace{.6\baselineskip}
\noindent\begin{minipage}{\linewidth}
\color{forest}\hrule height .55pt
\vspace{.5\baselineskip}
\hspace*{.85em}\begin{minipage}{\dimexpr\linewidth-1.7em\relax}
\color{ink}\setlength{\parindent}{0pt}\setlength{\parskip}{0pt}
\textbf{Problem 2.6.6.} If $H$ is a discrete one-dimensional Schrödinger operator and $\phi$ is a well-localized initial state for which $\mu_{\phi,\ac}\ne 0$, prove that
\begingroup
\setlength{\abovedisplayskip}{4.5pt}\setlength{\belowdisplayskip}{4.5pt}
\setlength{\abovedisplayshortskip}{3pt}\setlength{\belowdisplayshortskip}{4.5pt}
\begin{equation}\label{df-original}
 \beta^-_\phi(p)=1
\end{equation}
\endgroup
or provide a counterexample.
\end{minipage}\par
\vspace{.5\baselineskip}\hrule height .55pt
\end{minipage}\par\addvspace{.5\baselineskip}

Corollary~\ref{df} answers the question affirmatively. Under the spectral hypothesis in the problem, we prove~\eqref{df-original}, equation~\hyperlink{problem266}{(2.6.40)} in the monograph, for every $p>0$ with $M_p(0)<\infty$. Theorem~\ref{main} yields a stronger conclusion about the spatial distribution. For a normalized initial state, let $q>0$ be the mass of the absolutely continuous part of its spectral measure. Fix any $0<\eta<q$. We can choose a speed $v>0$ so that the probability of finding the particle beyond distance $v|t|$ from the origin is at least $\eta$ for all sufficiently large $|t|$. This bound requires no initial moment condition. Those sites alone contribute at least $\eta v^2 t^2$ to $M_2(t)$, so $\sqrt{M_2(t)}$ grows at least linearly.

For potentials $V(n)=o(|n|^{-1})$, the preprint of Damanik and Zhao~\cite{DZ} states two-sided moment bounds for nonzero absolutely continuous states with finite initial moment of the corresponding order. In their preprint of 22 December 2026, Mahapatra and Chowdhury~\cite{MC} study a half-line endpoint state. Under finite-band Szegő and regularity assumptions, they determine the limiting mass below each fixed positive speed. For the Jacobi operators below, we obtain a pointwise lower bound at a suitably chosen speed on both the line and the half-line. The bound applies to the full wave packet and requires neither decay of the potential nor a finite-band spectrum.

\Needspace{9\baselineskip}
\subsection{Model}
On $\ell^2(\Lambda)$ we consider the Jacobi operator
\begin{equation}\label{J}
 (Hu)(n)=a_{n-1}u(n-1)+b_nu(n)+a_nu(n+1),
 \qquad 0<a_n\le A<\infty,\quad b_n\in\R .
\end{equation}
On the half-line we omit the term involving the left neighbor at the endpoint. Set
\begin{equation}\label{eq:1-3}
 D(H)=\{u\in\ell^2(\Lambda):(b_nu(n))_{n\in\Lambda}\in\ell^2(\Lambda)\}.
\end{equation}
Section~2 proves that $H$ is self-adjoint on this domain.
The hypothesis $\mu_{\phi,\ac}\ne 0$ in Problem~2.6.6 is equivalent to $q>0$. The initial state may also have a singular component. We impose no normalization and allow moments to take the value $+\infty$.

The time-averaged estimate for the second moment extends to all positive orders. For the discrete Schrödinger operator on the line with a bounded real potential and an initial state with $q>0$, the Guarneri--Combes--Last bound reads
\begin{equation}\label{eq:1-5}
 \frac1T\int_0^T M_p(t)\dd t\ge c_pT^p
 \qquad (c_p>0,\ T\ge1).
\end{equation}
Guarneri~\cite{G} and Combes~\cite{Combes} proved earlier estimates under stronger assumptions. Last~\cite{Last} established the form used here. See also \cite[Theorem 1.8.8 and p.~78]{DF} with $\alpha=1$, after normalizing the state.

Just before Problem~2.6.6, Damanik and Fillman~\cite[p.~179]{DF} observe that for suitable initial states both time-averaged exponents and the unaveraged upper exponent equal $1$. Here $M_p(0)<\infty$ suffices when $q>0$. Indeed, averaging~\eqref{eq:4-25} over $[0,T]$ yields an upper bound of order $T^p$ for $T\ge1$, matching the lower bound above. If $M_p(t)=o(t^p)$, its time average would be $o(T^p)$, since~\eqref{eq:4-25} bounds $M_p$ on compact time intervals. Hence $M_p(t)$ is comparable to $t^p$ along some sequence tending to infinity. The lower exponent in Definition~\ref{def:beta} depends on how slowly the moment can grow along other sequences.

\Needspace{6\baselineskip}
\subsection{Main Results}

\begin{thm}\label{main}
Let $H$ be the full-line or half-line Jacobi operator in~\eqref{J}--\eqref{eq:1-3}. Suppose $q>0$. For every $0<\eta<q$ there exist $v>0$ and $T\ge1$, depending only on $H,\varphi,\eta$, such that
\begin{equation}\label{out}
 \sum_{|n|>v|t|}|\varphi_t(n)|^2\ge\eta\qquad (|t|\ge T).
\end{equation}
For every $p>0$ with $M_p(0)<\infty$ there exists $C_p=C(p,A,\varphi)<\infty$ such that, with the same $v,T$,
\begin{equation}\label{both}
 \eta v^p|t|^p\le M_p(t)\le C_p|t|^p\qquad (|t|\ge T).
\end{equation}
\end{thm}

\begin{remark}\label{rem:orders}
The same $v$ and $T$ work in both time directions and for every moment order in~\eqref{both}. The lower bound keeps $M_p(t)/|t|^p$ away from zero. Growth of order $t^p/\log t$ as $t\to+\infty$, for instance, would still yield exponent $1$, although the ratio would tend to zero.
\end{remark}
\begin{cor}\label{df}
Let $\Lambda=\Z$, $a_n=1$, and $b_n=V(n)$ with $V$ any bounded real potential. If $q>0$, then for every $p>0$ with $M_p(0)<\infty$,
\begin{equation}\label{eq:1-8}
 \beta^-_\varphi(p)=
 \liminf_{t\to+\infty}\frac{\log(1+M_p(t))}{p\log t}=1 .
\end{equation}
\end{cor}
The operator and exponent are those of Damanik and Fillman~\cite[(2.2.1) and (1.8.20)]{DF}. An initial state with compact support or exponential decay has finite moments of all positive orders. For such states with $q>0$, Corollary~\ref{df} answers their question~\mbox{\cite[Problem~2.6.6, p.~179]{DF}} in the affirmative for every $p>0$. More generally, for a fixed $p>0$ we need only $M_p(0)<\infty$ in addition to $q>0$. The bounds in~\eqref{both} imply that the quotient in Corollary~\ref{df} converges to $1$.

\Needspace{6\baselineskip}
\subsection{Scope and Comparison}

For $V(n)=o(|n|^{-1})$, Damanik and Zhao~\cite{DZ} state two-sided moment bounds in any dimension. Their result applies to nonzero absolutely continuous states for which the moment in question is finite initially. For a half-line endpoint state under finite-band hypotheses, Mahapatra and Chowdhury~\cite{MC} determine the limiting mass below each fixed positive speed. Table~\ref{tab:problem} compares these results with \hyperlink{problem266}{Problem~2.6.6}. Two features matter here. The lower exponent depends on the moment at individual times, and the initial state may contain both absolutely continuous and singular components.
\begin{table}[!htb]
\small
\refstepcounter{table}\label{tab:problem}
\noindent{\bfseries Table~\thetable.}\quad Results Related to Problem~2.6.6\par
\smallskip
\setlength{\tabcolsep}{.48em}
\begin{tabularx}{\linewidth}{@{}>{\raggedright\arraybackslash}p{.212\linewidth}>{\raggedright\arraybackslash}p{.335\linewidth}>{\raggedright\arraybackslash}X@{}}
\toprule
\textbf{Source and Method} & \textbf{Setting} & \textbf{Conclusion and Scope}\\
\midrule
Guarneri, Combes and Last~\cite{G,Combes,Last}{\footnotesize\newline 1989, 1993, 1996\newline \emph{Time averaging}}
 & Bounded real potential on $\Z$, $q>0$ and $M_p(0)<\infty$.
 & Last's estimate and the upper moment bound yield $1$ for both averaged exponents and the unaveraged upper exponent. The unaveraged lower exponent remains undetermined by these bounds.\\
\addlinespace
Damanik, Lukic and Yessen~\cite{DLY}{\footnotesize\newline 2015\newline \emph{Periodic approximation}}
 & Baire-generic limit-periodic potentials and nonzero exponentially decaying states.
 & The upper exponent is $1$. A sequence of times suffices for this conclusion.\\
\addlinespace
Zhang and Zhao~\cite{ZZ}{\footnotesize\newline 2017\newline \emph{Modified spectral transform}}
 & Analytic one-frequency potentials, irrational frequency and purely absolutely continuous spectrum for almost every phase.
 & Both exponents are $1$ for almost every phase and every nonzero exponentially decaying state. This settles the exponent question in that setting.\\
\addlinespace
Damanik and Zhao~\cite{DZ}{\footnotesize\newline 2025 (v6, 2026)\newline \emph{Mourre estimate}}
 & $V(n)=o(|n|^{-1})$ in any dimension, nonzero absolutely continuous states and finite initial moment of order $p$.
 & The theorem states two-sided bounds of order $t^p$ at large times for states in the absolutely continuous subspace.\\
\addlinespace
Mahapatra and Chowdhury~\cite{MC}{\footnotesize\newline 2026\newline \emph{Szegő asymptotics and projection kernels}}
 & Half-line endpoint state $\delta_0$ under the finite-band Szegő and regularity assumptions below.
 & The limiting mass below each fixed speed $s>0$ is explicit. The formula implies the low-speed estimate under the conditions discussed below.\\
\midrule
\textbf{Corollary~\ref{df}}{\footnotesize\newline \emph{Moment bounds}}
 & Any bounded real potential on $\Z$, $q>0$ and $M_p(0)<\infty$.
 & The unaveraged lower exponent is $1$ for each such $p>0$, as requested in~\hyperlink{problem266}{(2.6.40)}.\\
\addlinespace
\textbf{Theorem~\ref{main}}{\footnotesize\newline \emph{Clipping and variation}}
 & Jacobi operators in~\eqref{J} and $q>0$, including mixed spectral measures.
 & For each $0<\eta<q$, a fixed speed works at all large $|t|$ in~\eqref{out}. Finite $M_p(0)$ yields the two-sided bounds~\eqref{both}.\\
\bottomrule
\end{tabularx}
\end{table}

The lower bound in~\eqref{out} requires no initial moment condition. The moment condition in~\eqref{both} applies to $\varphi$ itself and imposes no separate decay assumption on $\rhoac\varphi$. On the half-line, $q>0$ restricts the coefficients. Cojuhari and Janas~\cite[Theorem 2.2(b)]{CJ} showed that bounded hopping and an unbounded diagonal preclude absolutely continuous spectrum. For bounded half-line matrices, $\inf_n a_n=0$ also precludes such spectrum by a result of Dombrowski~\cite{Dom} recalled in \cite[Theorem 4.11.3 and p.~399]{DF}. On the line one end can supply absolutely continuous spectrum even when the diagonal is unbounded at the other end, as the decomposition~\eqref{eq:2-15} shows.

\Needspace{12\baselineskip}
Germinet, Kiselev and Tcheremchantsev~\cite[Theorem 2.1]{GKT} considered discrete Schrödinger operators on the half-line with polynomially bounded potentials. They applied a smooth spectral cutoff to the endpoint state and obtained lower bounds on Laplace time averages of the position moments. The bounds involve integrals over energy of negative powers of transfer matrix norms. Leal de Oliveira and de Carvalho~\cite[Theorem 3.1, (3.21)]{OC} extended this estimate to matrix-valued half-line Jacobi operators with real symmetric coefficients. They assume polynomial growth bounds on the potentials and uniform bounds on the off-diagonal blocks and their inverses. In each case the energy integral runs over a bounded set of positive Lebesgue measure. The smooth cutoff is nonnegative, has compact support and equals one on this set.

Transfer matrices also control the spatial distribution at individual times. For a bounded real potential on the line and the initial state $\delta_0$, Damanik and Tcheremchantsev~\cite[Theorem 1]{DT} obtained upper bounds on the left and right outside probabilities using transfer matrices at complex energies. In~\eqref{out}, the absolutely continuous mass of the initial state yields a lower bound on the mass outside a symmetric interval whose radius grows linearly with time.

For the discrete Schrödinger operator on the line with pure point spectrum, Simon~\cite[Theorem 1.2]{S} proved that $M_2(t)/t^2\to0$ for every state with $M_2(0)<\infty$. For bounded real potentials, Black, Damanik, Malinovitch and Young~\cite[preprint, Theorem 4.4]{BDMY} extended this conclusion to operators that may also have continuous spectrum. The limit holds for every state in the pure point subspace with $M_2(0)<\infty$. By~\eqref{both}, any positive absolutely continuous mass in the initial state forces this ratio to stay bounded away from zero at large times. This requires no separate decay assumption on the singular component.

In the discussion following Theorem~4.10, Damanik, Malinovitch and Young~\cite[p.~1014]{DMY} single out the problem of proving $\beta^-_\varphi(2)=1$ for initial states with nonzero absolutely continuous mass. Their Open Question~4 concerns the forms of ballistic transport implied by purely absolutely continuous spectrum in one dimension. In the discrete model, setting $p=2$ in~\eqref{both} yields linear growth of the position norm for every nonzero state with $M_2(0)<\infty$ under that spectral hypothesis. Strong ballistic transport further requires convergence of the rescaled Heisenberg position on the state to a nonzero vector~\cite[Definition 2.1]{DMY}.

The distinction between a velocity limit and a transport exponent already appears in periodic approximation. For periodic block Jacobi matrices with invertible hopping blocks, Damanik, Lukic and Yessen~\cite[Theorems 1.6 and 1.7]{DLY} proved that the strong velocity limit exists on the domain of the position operator. The limiting operator has trivial kernel. For limit-periodic potentials, the same authors identified a residual set in the uniform norm. For each corresponding full-line discrete Schrödinger operator, every nonzero exponentially decaying state has upper transport exponent $1$ at every positive order. Lower bounds along a sequence of times can suffice for the upper exponent to reach $1$, whereas~\eqref{out} must hold at all sufficiently large times.

\Needspace{5\baselineskip}
\begin{example}\label{ex:speeds}
The speed in~\eqref{out} depends on the operator even for periodic potentials. On the full line take $a_n=1$ and let $b_n$ be a positive coupling constant times a fixed periodic potential. Assume that the period is at least two and that the values on a period cell are pairwise distinct. The spectrum is purely absolutely continuous by Floquet theory~\cite[Theorem 7.2.7]{DF2}, so that $q=1$ for the initial state $\delta_0$. Abdul-Rahman, Darras, Fischbacher and Stolz~\cite[preprint, (1), (5), (17) and Theorem 2.2]{ADFS} used cell indices as position coordinates for this initial state. They proved that in these coordinates the asymptotic root mean square speed tends to zero as the coupling tends to infinity. A site index equals the period times its cell index up to a bounded offset. By the reverse triangle inequality, the offset contributes at most a constant divided by time to the corresponding speed. Fix $0<\eta<1$. At each fixed coupling, letting $t\to+\infty$ in~\eqref{both} yields $\sqrt\eta\,v\le\lim_{t\to+\infty} M_2(t)^{1/2}/t$. The right-hand side now tends to zero as the coupling tends to infinity. Hence no positive speed works uniformly for this family.
\end{example}

Quantitative periodic approximation can preserve a strong velocity limit. For bounded limit-periodic Jacobi matrices on the line with $\inf_n a_n>0$, Fillman~\cite[Theorem 1.1]{F} imposed an exponential approximation condition. The periods increase strictly, each divides the next, and the next period sets the exponential rate for the current approximation. Han and Gomez Solis~\cite[Definition 1.2 and Theorem 1.1]{HGS} relaxed this condition. In their condition the exponential depends on the current period, with a rate determined by the coefficient bounds. The product of the approximation error, this exponential and the cube of the next period must tend to zero.

In the continuum, Young~\cite[Definition 1.1 and Theorem 1.2]{Y} studied one-dimensional limit-periodic Schrödinger operators. Under exponential approximation at a sufficiently high rate relative to the next period, Young proved the existence of a nonzero strong velocity limit. The result holds for a dense class of states that includes every nonzero Schwartz function. In Section~2 we use the lattice structure to pass from sites to polynomials.

For small real analytic quasiperiodic potentials with Diophantine frequency, Zhao~\cite[Theorem 1]{Z} proved linear growth of the position norm at every phase for nonzero states of finite initial second moment. Ge and Kachkovskiy~\cite[Section 2.4]{GK} established strong ballistic transport at every phase under a corresponding smallness condition. For one-frequency real analytic potentials with irrational frequency, Zhang and Zhao~\cite[Theorem 1]{ZZ} assumed purely absolutely continuous spectrum for almost every phase. They proved that for almost every phase both exponents equal $1$ for every nonzero exponentially decaying state. At each phase with purely absolutely continuous spectrum, Theorem~\ref{main} bounds $M_p(t)/|t|^p$ above and away from zero for all sufficiently large $|t|$. This holds for every $p>0$ and every nonzero state with $M_p(0)<\infty$.

Damanik and Zhao~\cite[Theorem 1.1]{DZ} state two-sided bounds for discrete Schrödinger operators in arbitrary dimension under the decay condition $V(n)=o(|n|^{-1})$. For $r>0$, the weighted norm of order $r$ grows like $t^r$ for nonzero absolutely continuous states of finite initial weighted norm. Its square is comparable to $\norm\varphi^2+M_{2r}(t)$, so $p=2r$ in our notation. Their upper bound is stated for general self-adjoint discrete Schrödinger operators~\cite[Proposition 4.1, (28)]{DZ}. In dimension one, the exterior mass bound in Theorem~\ref{main} holds for arbitrary bounded real potentials as soon as $q>0$. It applies directly to the full initial state, including its singular component, without any localization in energy.

On the half-line, the mass up to distance $v|t|$ has a useful interpretation in terms of polynomial approximation. In the spectral representation at the endpoint, projection onto the sites $0,\ldots,d$ with $d=\lfloor v|t|\rfloor$ corresponds to projection onto polynomials of degree at most $d$. With $\mu$ the spectral measure of $\delta_0$, denote this orthogonal projection in $L^2(\mu)$ by $\Pi_d$. For the endpoint state, the mass beyond the first $d+1$ sites equals the squared error of best polynomial approximation to $\osc$. Adhikari~\cite[preprint, (45) and (47)]{A} characterized the best polynomial approximation error in a Krylov subspace in terms of the spectral measure. For a half-line Jacobi matrix, tridiagonality identifies this error with the norm of the spatial tail. Since the degree bound grows with time, decay against each fixed polynomial does not control the projection. Section~3 handles the growing degree directly, independently of the finite-band formula discussed below.

In their preprint of 22 December 2026, Mahapatra and Chowdhury~\cite{MC} determine the limiting mass below each fixed positive speed for a class of finite-band endpoint measures. On this class their formula is more precise than~\eqref{out}. Its low-speed consequence extends to measures satisfying a local condition, although some endpoint measures fall outside even this larger class.

Mahapatra and Chowdhury~\cite[(4), Proposition 1 and Appendix A]{MC} derive their velocity law from the correspondence between spatial tails and polynomial approximation. Let $K$ be a finite union of disjoint nondegenerate compact intervals and let $\rho_K$ be its equilibrium probability measure. Their hypothesis on the endpoint measure $\mu=w\dd E+\mu_{\rm pp}$ includes the Szegő condition
\begin{equation}\label{eq:1-9}
 \int_K\log w\dd\rho_K>-\infty .
\end{equation}
The absolutely continuous part is carried by $K$ and the pure point part lies outside the band interiors. The support of $\mu$ consists of $K$ and isolated atoms $E_j$ outside $K$ satisfying $\sum_j\operatorname{dist}(E_j,K)^{1/2}<\infty$. The density is locally bounded in the band interiors away from a finite set. For each $s>0$, their velocity law~\cite[(5), (7)--(8)]{MC} reads
\begin{equation}\label{eq:1-10}
 \lim_{t\to+\infty}\sum_{0\le n<st}|(\ev\delta_0)(n)|^2
 =\mu_{\rm pp}(\R)+\mu_{\ac}\{E:c_K(E)<s\},
 \qquad c_K(E)=\frac1{\pi\rho_K'(E)} .
\end{equation}
Here $\mu_{\ac}=w\dd E$ and the equilibrium density $\rho_K'$ is positive and finite in the band interiors. The geometry of the bands thus enters the limiting distribution at each positive speed through the equilibrium density. Its proof uses the $L^2$ asymptotics of orthogonal polynomials due to Christiansen, Simon and Zinchenko~\cite[Theorem 8.1]{CSZ}. See \cite[Appendix A, (A5)]{MC}.

At low speeds one can pass from the endpoint state to more general spectral vectors. Let $\mu=w\dd E+\mu_{\rm s}$ be any finite positive measure with finite absolute moments of all orders and $\mu_{\rm s}$ singular with respect to Lebesgue measure. Fix $f\in L^2(\mu)$ with $f=0$ almost everywhere with respect to $\mu_{\rm s}$. With $d=\lfloor v|t|\rfloor$, the estimate we need is
\begin{equation}\label{eq:1-11}
 \lim_{v\downarrow0}\limsup_{|t|\to\infty}
 \sup_{\substack{\deg P\le d\\ \norm P_{L^2(\mu)}\le1}}
 \left|\int_\R \osc f\overline P\dd\mu\right|=0 .
\end{equation}
Suppose first that $w\dd E$ is carried by $K$ and satisfies the Szegő condition above. The velocity law then implies the estimate for arbitrary $\mu_{\rm s}$, with no local upper bound on $w$ required.

Set $\dd\nu_m=\min(w,m)\dd E$ and $f_m=f\ind_{\{w\le m\}}$ for $m\ge1$. The Szegő condition implies $w>0$ almost everywhere on $K$, hence $\operatorname{supp}\nu_m=K$ and $0<\nu_m(\R)<\infty$. Truncation leaves the negative part of $\log w$ unchanged, and normalization shifts the logarithm by a constant. Thus the normalized measure satisfies \cite[Proposition 1]{MC} with bounded density and no singular part. Let $\Pi_j^{(m)}$ denote projection onto polynomials of degree at most $j$ in $L^2(\nu_m)$. For fixed $v>0$ and any fixed integer $k\ge0$, we have $d+k<2v|t|$ for all sufficiently large $|t|$. Applying the formula at speed $2v$, undoing the normalization and using complex conjugation for negative times, we obtain
\begin{equation}\label{eq:1-12}
 \limsup_{|t|\to\infty}\norm{\Pi_{d+k}^{(m)}\osc}_{L^2(\nu_m)}^2
 \le \nu_m\{E:c_K(E)<2v\}
 \longrightarrow 0\qquad(v\downarrow0).
\end{equation}
The last limit follows from positivity of $c_K$ almost everywhere in the bands.

For $\eps>0$, choose $m$ large and then a polynomial $Q$ such that
\begin{equation}\label{eq:1-13}
 \norm{f-f_m}_{L^2(\mu)}+\norm{f_m-Q}_{L^2(\nu_m)}<\eps .
\end{equation}
The first term tends to zero by dominated convergence. For the second, compactness of the support of $\nu_m$ ensures that polynomials are dense in the corresponding space of square-integrable functions. Fix $k\ge0$ large enough that $\deg Q\le k$. Since $f_m\dd\mu=f_m\dd\nu_m$ and $\nu_m\le\mu$, each admissible $P$ satisfies
\begin{equation}\label{eq:1-14}
\begin{aligned}
 \left|\int_\R\osc f\overline P\dd\mu\right|
 &\le\eps+\left|\int_\R\osc Q\overline P\dd\nu_m\right|\\
 &\le\eps+\norm Q_{L^\infty(\nu_m)}
                    \norm{\Pi_{d+k}^{(m)}\osc}_{L^2(\nu_m)} .
\end{aligned}
\end{equation}
The last inequality uses the fact that $\overline QP$ is a polynomial of degree at most $d+k$ on the real line and that $\norm P_{L^2(\nu_m)}\le1$. We take the supremum and then the limit superior in time. Letting $v\downarrow0$ yields the upper bound $\eps$. The estimate follows as $\eps\downarrow0$.

The same argument applies locally. If $f$ vanishes off a nondegenerate compact interval $I$ on which the Szegő condition holds with respect to $\rho_I$, use $\dd\nu_m=\ind_I\min(w,m)\dd E$. The measure outside $I$ need satisfy no further condition. More generally, suppose a sequence of such intervals $I_j$ covers almost every point with respect to $w\dd E$. Restrict $f$ to the disjoint pieces $I_j\setminus\bigcup_{i<j}I_i$ and apply the preceding estimate to each of the first $N$ pieces. The triangle inequality then bounds the finite sum. Since $\Pi_d$ is contractive, the remaining error is bounded uniformly in $d,t$ by the $L^2(\mu)$ norm of the tail. This norm tends to zero as $N\to\infty$.

Lemma~\ref{osc} proves the low-speed estimate without any band or logarithmic integrability assumption. For example, let $w$ be the indicator of a nowhere dense compact set of positive Lebesgue measure. Every nondegenerate interval contains an open subinterval on which $w$ vanishes, so even the local Szegő condition fails. Normalize $w\dd E$ to a probability measure and orthonormalize the monomials, choosing positive leading coefficients. Compactness of the support ensures that these polynomials form a basis and that multiplication by the independent variable is bounded. Symmetry and degree make its matrix tridiagonal. The positive leading coefficients ensure that the off-diagonal entries are positive. The normalized measure is therefore the endpoint measure of a bounded half-line Jacobi matrix.

Thus the endpoint measure is purely absolutely continuous and Lemma~\ref{osc} applies, even though no nondegenerate interval satisfies the local Szegő condition.

\Needspace{6\baselineskip}
\subsection{Proof Strategy and Outline}

For $f$ as in~\eqref{eq:1-11} and each fixed polynomial, the Riemann--Lebesgue lemma implies decay of the oscillatory integral. Here we take the supremum of the absolute value over the unit ball of polynomials of degree at most $d=\lfloor v|t|\rfloor$. We show that its upper limit as $|t|\to\infty$ tends to zero as $v\downarrow0$. Mahapatra and Chowdhury~\cite[Appendix A, (A12), (A15)--(A16), and Appendix G, (G6)--(G10)]{MC} use smooth spectral cutoffs in the finite-band argument. In Appendix G they treat a specific infinite-band model by duality over polynomials whose degree grows superlinearly in time and by approximation with interval indicators. This argument uses a Bernstein--Walsh bound and contour deformation. For general measures we truncate the real and imaginary parts of $P$ separately at height $B$. Counting intervals of monotonicity bounds the total variation of the truncated function $P_B$ by $4Bd$. Square integrability of $f$ controls the truncation error uniformly in $P$. We approximate $fw$ by a smooth function and integrate by parts to obtain the factor $d/|t|\le v$ in~\eqref{bound}. This establishes the double limit without computing a distribution at any fixed positive speed.

Comparison with the free Jacobi matrix raises a separate scattering problem. Consider a half-line endpoint measure supported on $[-1,1]$ and the corresponding even measure on the unit circle under the Szegő map. Denisov and Young~\cite[Theorem 1.1]{DY} proved existence and completeness of the free wave operators when the Verblunsky coefficients are square summable and satisfy their condition (1.7). Denisov~\cite[Theorem 1.2]{D} showed that square summability alone does not ensure their existence. On the full line we cut a single bond and compare the original operator with the direct sum of the two half-line restrictions. The perturbation has rank two, so Kato's theorem applies in both time directions.

In Section~2, Proposition~\ref{prop:projection} identifies the half-line spatial projection with a polynomial projection. Cutting one bond reduces the full-line problem to two half-lines. In Section~3 we prove Lemma~\ref{osc} independently of the finite-band formula. In Section~4, Lemma~\ref{lem:slow} transfers this estimate to the absolutely continuous subspace, and Lemma~\ref{lem:upper} bounds the moments by means of truncated spatial weights. Spatial truncation can destroy the orthogonality of the two spectral components. To recover the exterior mass bound~\eqref{out}, we use conservation of the inner product between the evolving absolutely continuous component and the full evolving state. The moment bound then completes~\eqref{both}.

\Needspace{6\baselineskip}
\subsection{Notation}

Inner products are linear in the second variable. Norms without a subscript refer to the underlying Hilbert space or to its operator norm. The vector $\delta_n$ is the coordinate vector at $n$, and $\ind_S$ is the indicator of a set $S$. A limit as $|t|\to\infty$ refers to both time directions. In particular, $\limsup_{|t|\to\infty}$ means $\lim_{R\to\infty}\sup_{|t|\ge R}$.

\Needspace{10\baselineskip}
\section{Preliminaries}
The position operator $X$ on $\ell^2(\Lambda)$ acts by $(X\varphi)(n)=n\varphi(n)$ with $D(X)=\{\varphi:M_2(0)<\infty\}$. For $v>0$ and $t\in\R$, define the spatial projection $\cone$ by
\begin{equation}\label{space-action}
 (\cone u)(n)=\ind_{\{|n|\le v|t|\}}u(n),\qquad n\in\Lambda .
\end{equation}
The projection in~\eqref{space-action} retains the boundary sites. Thus $\norm{(1-\cone)\varphi_t}^2$ is the mass in~\eqref{out}.

Let $\mu$ be a finite positive measure on $\R$ with finite absolute moments of all orders. For $d\in\N_0$, let $\poly_d$ be the image in $L^2(\mu)$ of the complex polynomials of degree at most $d$. Denote the orthogonal projection onto $\poly_d$ by $\Pi_d$. Distinct polynomials may represent the same element of $L^2(\mu)$.

Let $M_b$ denote multiplication by the real sequence $(b_n)$ on the maximal domain~\eqref{eq:1-3} of the operator in~\eqref{J}. Every finitely supported vector belongs to $D(M_b)$, so this domain is dense. Since the diagonal entries are real, $M_b$ is symmetric. For $y\in D(M_b^*)$, testing the adjoint identity against each coordinate vector $\delta_n$ shows that $(M_b^*y)(n)=b_n y(n)$. Since $M_b^*y\in\ell^2$, we have $y\in D(M_b)$ and therefore $M_b=M_b^*$.

Set $(S_a u)(n)=a_nu(n+1)$. Then
\begin{equation}\label{eq:2-1}
 \norm{S_a u}^2=\sum_{n\in\Lambda}a_n^2|u(n+1)|^2\le A^2\norm u^2 .
\end{equation}
Its adjoint satisfies $(S_a^*u)(n)=a_{n-1}u(n-1)$, with value zero at the left endpoint in the half-line case. Thus $S_a+S_a^*$ is bounded and self-adjoint with norm at most $2A$. The adjoint formula for bounded perturbations yields
\begin{equation}\label{eq:2-2}
 (M_b+S_a+S_a^*)^*=M_b^*+S_a+S_a^*,\qquad
 D((M_b+S_a+S_a^*)^*)=D(M_b^*)=D(M_b).
\end{equation}
Hence $H$ is self-adjoint and the evolution $\ev$ is unitary for all real times.

Now take $\Lambda=\N_0$ and set $\mu(F)=\norm{\ind_F(H)\delta_0}^2$ for each Borel set $F\subset\R$. Since $H$ maps finitely supported vectors to finitely supported vectors, for every integer $j\ge0$ we have $\delta_0\in D(H^j)$. By the spectral theorem,
\begin{equation}\label{eq:2-3}
 \mu(\R)=1,\qquad
 \int_\R |E|^{2j}\dd\mu(E)=\norm{H^j\delta_0}^2<\infty.
\end{equation}
For any $s>0$, choose $2j\ge s$. The bound $|E|^s\le1+|E|^{2j}$ ensures that the corresponding absolute moment is finite.

Each application of $H$ extends the support by at most one site to the right. If $H^j\delta_0$ is supported in $\{0,\ldots,j\}$, then
\begin{equation}\label{eq:2-4}
 (H^{j+1}\delta_0)(j+1)=a_j(H^j\delta_0)(j).
\end{equation}
Starting from $(H^0\delta_0)(0)=1$, we obtain $(H^j\delta_0)(j)=a_0\cdots a_{j-1}>0$ by induction. The coordinate matrix of the first $d+1$ vectors is therefore triangular with nonzero diagonal entries, so
\begin{equation}\label{eq:2-5}
 \operatorname{span}\{\delta_0,\ldots,\delta_d\}
 =\operatorname{span}\{H^j\delta_0:0\le j\le d\}.
\end{equation}
This argument requires each finite product to be nonzero and allows $\inf_n a_n=0$.

To allow for unbounded $H$, consider the map $g\mapsto g(H)\delta_0$ first on bounded Borel functions. Since
$\norm{g(H)\delta_0}^2=\int |g|^2\dd\mu$, this map extends by continuity to an isometry on $L^2(\mu)$ with closed range. Truncating $E^j$ to $[-R,R]$, we find that
\begin{equation}\label{eq:2-6}
 \norm{H^j\delta_0-H^j\ind_{[-R,R]}(H)\delta_0}^2
 =\int_{|E|>R}|E|^{2j}\dd\mu(E)\longrightarrow0 .
\end{equation}
The range thus contains every $H^j\delta_0$ and hence every finitely supported vector. Since the range is closed, it equals $\ell^2(\N_0)$, which proves cyclicity at the endpoint. Denote the inverse of this surjective isometry by $U$. The spectral calculus implies
\begin{equation}\label{eq:2-7}
 U\delta_0=1,\qquad U H^j\delta_0=E^j,\qquad U\ev u=\osc Uu.
\end{equation}
The last identity holds first for $u=g(H)\delta_0$ with $g$ bounded and extends by density because the operators on both sides are bounded.

\Needspace{9\baselineskip}
\begin{proposition}\label{prop:projection}
Let $\mu$ be the spectral measure of the half-line endpoint vector $\delta_0$ and let $U$ be the spectral transform in~\eqref{eq:2-7}. For $v>0$, $t\in\R$ and $d=\lfloor v|t|\rfloor$,
\begin{equation}\label{eq:2-8}
 U\cone U^{-1}=\Pi_d .
\end{equation}
\end{proposition}
\noindent\textbf{Proof.}\quad
By~\eqref{space-action}, the range of $\cone$ on the half-line is the span of $\delta_0,\ldots,\delta_d$. Equations~\eqref{eq:2-5} and~\eqref{eq:2-7} show that $U$ maps this span onto $\poly_d$. Since $U$ is unitary, it also maps the orthogonal complement of this span onto $\poly_d^\perp$. Hence $U\cone U^{-1}$ is the orthogonal projection onto $\poly_d$.\hfill\qedsymbol

\Needspace{8\baselineskip}
On the full line, we cut the bond between sites $0$ and $1$ by setting
\begin{equation}\label{eq:2-9}
 H_D=H-a_0\bigl(\inner{\delta_1}{\,\cdot\,}\delta_0+
                           \inner{\delta_0}{\,\cdot\,}\delta_1\bigr)
       \quad\text{on }D(H).
\end{equation}
This decouples the sites $n\le0$ from the sites $n\ge1$. With the two half-lines indexed by $-n$ and $n-1$, respectively, we have $H_D=H_{\rm L}\oplus H_{\rm R}$. The remaining hopping coefficients on both sides are positive and bounded by $A$. The sequence $(b_nu(n))_{n\in\Z}$ is square summable if and only if both of its half-line restrictions are square summable, so $D(H_D)=D(H)$. The difference $H_D-H$ acts on $\operatorname{span}\{\delta_0,\delta_1\}$ by the matrix
\begin{equation}\label{eq:2-10}
 \begin{pmatrix}0&-a_0\\-a_0&0\end{pmatrix},
\end{equation}
and it vanishes on the orthogonal complement within the common domain. Its bounded extension is self-adjoint with nonzero singular values $a_0,a_0$ and hence is of trace class.

Let $H_0$ be self-adjoint and let $H_1=H_0+K$, where $K$ is bounded, self-adjoint, and of trace class. By Kato's theorem~\cite[Theorem 1, (1.1)]{Kato}, the strong limits
\begin{equation}\label{eq:2-11}
 \operatorname*{s-lim}_{t\to\pm\infty}
       e^{\ii tH_1}e^{-\ii tH_0}P_{\ac}(H_0)
\end{equation}
exist and are partial isometries with initial space $\Hac(H_0)$ and final space $\Hac(H_1)$. Here $H_0$ may be unbounded.

Take $H_0=H$ and $H_1=H_D$. Fix $u\in\Hac(H)$, so that $P_{\ac}(H)u=u$. The two limits define fixed vectors
\begin{equation}\label{eq:2-12}
 g^\pm=\lim_{t\to\pm\infty}e^{\ii tH_D}\ev u\in\Hac(H_D).
\end{equation}
By unitarity, in the respective time directions we have
\begin{equation}\label{eq:2-13}
 \norm{\ev u-e^{-\ii tH_D}g^\pm}
 =\norm{e^{\ii tH_D}\ev u-g^\pm}\longrightarrow0 .
\end{equation}
Set $g^\pm=g^\pm_{\rm L}\oplus g^\pm_{\rm R}$. For every Borel set $F$ of Lebesgue measure zero,
\begin{equation}\label{eq:2-14}
 0=\norm{\ind_F(H_D)g^\pm}^2
 =\norm{\ind_F(H_{\rm L})g^\pm_{\rm L}}^2+
   \norm{\ind_F(H_{\rm R})g^\pm_{\rm R}}^2 .
\end{equation}
Both terms vanish separately. Thus each of the four half-line components for the two time directions belongs to the absolutely continuous subspace of its half-line operator. Conversely, the same identity shows that the direct sum of two absolutely continuous vectors is absolutely continuous. Completeness of the wave operators now yields
\begin{equation}\label{eq:2-15}
 \Hac(H)\simeq\Hac(H_D)
 =\Hac(H_{\rm L})\oplus\Hac(H_{\rm R}).
\end{equation}

\Needspace{13\baselineskip}
\section{Polynomial Projections}
By Proposition~\ref{prop:projection} and~\eqref{eq:2-8}, the mass on the first $d+1$ sites of the half-line equals the squared norm of the projected spectral vector. The next lemma estimates this norm for $d=\lfloor v|t|\rfloor$ and a general measure on the real line.

\begin{lem}\label{osc}
Let $\mu=w(E)\dd E+\mu_{\rm s}$ be a finite positive measure on the real line with finite absolute moments of all orders, where $\mu_{\rm s}$ is singular with respect to Lebesgue measure. Fix $f\in L^2(\mu)$ such that $f=0$ almost everywhere with respect to $\mu_{\rm s}$. Let $\Pi_d$ denote the orthogonal projection in $L^2(\mu)$ onto the space of complex polynomials of degree at most $d$, denoted by $\poly_d$. Then
\begin{equation}\label{small}
 \lim_{v\downarrow0}\limsup_{|t|\to\infty}
   \norm{\Pi_{\lfloor v|t|\rfloor}(\osc f)}_{L^2(\mu)}=0 .
\end{equation}
\end{lem}

\noindent\textbf{Proof.}\quad
Set $\dd\nu=w(E)\dd E$. By the moment assumption, every polynomial of degree at most $d$ belongs to $L^2(\mu)$. The subspace $\poly_d$ is finite-dimensional and hence closed. For every $P\in\poly_d$,
\begin{equation}\label{eq:3-2}
 \inner{P}{\osc f}_{L^2(\mu)}
 =\inner{P}{\Pi_d(\osc f)}_{L^2(\mu)} .
\end{equation}
If $\norm{P}_{L^2(\mu)}\le1$, the absolute value of the right-hand side is at most the norm of the projected vector. When this vector is nonzero, its normalization attains the bound. When it vanishes, both sides are zero. Since $f=0$ almost everywhere with respect to $\mu_{\rm s}$,
\begin{equation}\label{eq:3-3}
 \norm{\Pi_d(\osc f)}_{L^2(\mu)}
 =\sup_{\substack{P\in\poly_d\\\norm{P}_{L^2(\mu)}\le1}}
   \left|\int_\R\osc f\overline P\dd\nu\right|.
\end{equation}
The change of measure affects the integral alone. The unit ball is still defined with respect to $\mu$. In particular, $\norm{P}_{L^2(\nu)}\le1$.

For each element of the unit ball, fix a polynomial representative of degree at most $d$ and denote it by $P$. Fix $B>0$ and truncate the real and imaginary parts of $P$ separately to $[-B,B]$. Denote the resulting function by $P_B$. For $S=\{E:|P(E)|>B\}$, we have
\begin{equation}\label{eq:3-4}
 \nu(S)\le B^{-2}\int_S|P|^2\dd\nu\le B^{-2},\qquad
 \norm{P_B}_\infty\le \sqrt2 B.
\end{equation}
Set $x_+=\max(x,0)$. Pointwise,
\begin{equation}\label{eq:3-5}
 |P-P_B|^2=(|\operatorname{Re}P|-B)_+^2+
                 (|\operatorname{Im}P|-B)_+^2
             \le |P|^2\ind_S .
\end{equation}
We use the truncated function only inside the integral above. By the Cauchy--Schwarz inequality,
\begin{equation}\label{eq:3-6}
\begin{aligned}
 \left|\int_\R\osc f\,\overline{(P-P_B)}\dd\nu\right|
 &\le \left(\int_S|f|^2\dd\nu\right)^{1/2}
      \left(\int_S|P|^2\dd\nu\right)^{1/2}\\
 &\le\sup_{\nu(F)\le B^{-2}}\left(\int_F|f|^2\dd\nu\right)^{1/2}
   =:\omega(B).
\end{aligned}
\end{equation}
Since $|f|^2\in L^1(\nu)$, for any $\eps>0$ we can first choose $R$ so that $\int_{|f|>R}|f|^2\dd\nu<\eps^2/2$ and then take the truncation level so large that $R^2/B^2<\eps^2/2$. For each $F$ in the supremum, the integral over its intersection with $\{|f|\le R\}$ is at most $R^2/B^2$. Hence $\omega(B)\to0$, and the estimate is uniform in $P,d,t$.

For each nonconstant real component, the derivative has at most $d-1$ distinct real zeros. These divide the real line into at most $d$ intervals of monotonicity. Truncation preserves monotonicity and bounds the variation on each interval by $2B$. Constant components have zero variation, which also covers the case $d=0$. For any partition, the modulus of each complex increment is at most the sum of the absolute values of its real and imaginary parts. Hence
\begin{equation}\label{eq:3-7}
 \Var_\R(P_B)\le\Var_\R(\operatorname{Re}P_B)+
                      \Var_\R(\operatorname{Im}P_B)\le4Bd .
\end{equation}
The truncation map is $1$-Lipschitz, and polynomials are Lipschitz on compact intervals. Thus $P_B$ is locally absolutely continuous. On each compact interval, the integral of the absolute value of the derivative of each real component is bounded by the variation of that component. Exhausting the real line by such intervals, we obtain
$\int_\R |P_B'|\dd E\le 4Bd$.

Define $fw$ to be zero wherever $w=0$. Since $\nu$ is finite,
\begin{equation}\label{eq:3-8}
 \norm{fw}_{L^1(\R)}=\int |f|\dd\nu
 \le\nu(\R)^{1/2}\norm{f}_{L^2(\nu)}<\infty .
\end{equation}
For any $h\in C_c^1(\R;\mathbb C)$, the error in substituting $h$ for $fw$ satisfies
\begin{equation}\label{eq:3-9}
 \left|\int_\R\osc(fw-h)\overline{P_B}\dd E\right|
 \le\sqrt2 B\norm{fw-h}_1 .
\end{equation}
The product $h\overline{P_B}$ has compact support and is absolutely continuous on every closed bounded interval containing its support. Choose both endpoints outside the support so that the boundary terms vanish. For $t\ne0$, integration by parts yields
\begin{equation}\label{eq:3-10}
\begin{aligned}
 \int_\R\osc h\overline{P_B}\dd E
 &=\frac1{\ii t}\int_\R\osc
    \left(h'\overline{P_B}+h\overline{P_B'}\right)\dd E,\\
 \left|\int_\R\osc h\overline{P_B}\dd E\right|
 &\le\frac1{|t|}\left(\norm{h'}_1\norm{P_B}_\infty+
                 \norm{h}_\infty\int_\R|P_B'|\dd E\right)\\
 &\le\frac B{|t|}\left(\sqrt2\norm{h'}_1+4d\norm h_\infty\right).
\end{aligned}
\end{equation}
Combining the truncation and approximation errors with the oscillatory integral estimate, we obtain for every $P$ in the unit ball above
\begin{equation}\label{bound}
 \left|\int_\R\osc f\overline P\dd\mu\right|
 \le\omega(B)+\sqrt2 B\norm{fw-h}_1+
      \frac B{|t|}\left(\sqrt2\norm{h'}_1+4d\norm h_\infty\right).
\end{equation}

Fix $\eps>0$ and first choose $B$ so that $\omega(B)<\eps$. By the density of $C_c^1(\R;\mathbb C)$ in $L^1(\R;\mathbb C)$, we can then choose $h$ so that $\sqrt2 B\norm{fw-h}_1<\eps$. Both choices are independent of $v,t,d,P$. Set $d=\lfloor v|t|\rfloor$. Taking the supremum of the left-hand side of~\eqref{bound} over the polynomial unit ball and using $d/|t|\le v$, we obtain
\begin{equation}\label{eq:3-12}
 \norm{\Pi_{\lfloor v|t|\rfloor}(\osc f)}_{L^2(\mu)}
 \le 2\eps+\frac{\sqrt2 B}{|t|}\norm{h'}_1+4Bv\norm h_\infty .
\end{equation}
Fix $v>0$ and take the limit superior as $|t|\to\infty$. The right-hand side tends to $2\eps+4Bv\norm h_\infty$. The projection ranges are nested as $v$ increases, so the limit superior in time on the left is nondecreasing in $v$ and has a right limit as $v\downarrow0$. Letting $v\downarrow0$, we see that this limit lies between $0$ and $2\eps$. Finally, letting $\eps\downarrow0$ proves~\eqref{small}.\hfill\qedsymbol

\Needspace{13\baselineskip}
\section{Ballistic Bounds}
\begin{lem}\label{lem:slow}
For the Jacobi operator~\eqref{J} with domain~\eqref{eq:1-3} on the line or the half-line, every fixed $u\in\Hac(H)$ satisfies
\begin{equation}\label{slow}
 \lim_{v\downarrow0}\limsup_{|t|\to\infty}\norm{\cone\ev u}=0 .
\end{equation}
\end{lem}
\noindent\textbf{Proof.}\quad
The ranges of the spatial projections increase with $v$, so the norm of the projected vector is nondecreasing in $v$.

On the half-line, set $f=Uu$ in the spectral representation of Section~2. For every Borel set $F$,
\begin{equation}\label{eq:4-2}
 \norm{\ind_F(H)u}^2=\int_F|f|^2\dd\mu .
\end{equation}
Choose a Borel set $N$ of Lebesgue measure zero such that $\mu_{\rm s}(\R\setminus N)=0$. Since $u\in\Hac(H)$,
\begin{equation}\label{eq:4-3}
 0=\norm{\ind_N(H)u}^2=\int_N|f|^2\dd\mu_{\rm s}
   =\int_\R|f|^2\dd\mu_{\rm s}.
\end{equation}
Thus $f=0$ almost everywhere with respect to $\mu_{\rm s}$. Section~2 established that the endpoint spectral measure has finite absolute moments of all orders. By Proposition~\ref{prop:projection}, $U\cone U^{-1}=\Pi_{\lfloor v|t|\rfloor}$, so
\begin{equation}\label{eq:4-4}
 \norm{\cone\ev u}_{\ell^2(\N_0)}
 =\norm{U\cone U^{-1}U\ev u}_{L^2(\mu)}
 =\norm{\Pi_{\lfloor v|t|\rfloor}(\osc f)}_{L^2(\mu)} .
\end{equation}
Lemma~\ref{osc} now proves~\eqref{slow} on the half-line.

On the full line, take the scattering states $g^\pm$ from~\eqref{eq:2-12}--\eqref{eq:2-14}. For each time direction $\sigma\in\{+,-\}$, decompose the corresponding state as
$g^\sigma=g^\sigma_{\rm L}\oplus g^\sigma_{\rm R}$. Set $d=\lfloor v|t|\rfloor$. Inside the cone, the left half-line index $-n$ ranges from $0$ to $d$, and the right half-line index $n-1$ ranges from $0$ to $d-1$. The right side is empty when $d=0$. Extending the sum on the right up to index $d$, we obtain
\begin{equation}\label{eq:4-5}
 \norm{\cone e^{-\ii tH_D}g^\sigma}^2
 \le\sum_{\alpha\in\{\mathrm L,\mathrm R\}}
       \norm{\ind_{\{0,\ldots,d\}}e^{-\ii tH_\alpha}g^\sigma_\alpha}^2 .
\end{equation}

Fix $\eps>0$. For each of the four fixed components $g^\sigma_\alpha$, use the half-line estimate~\eqref{slow} to choose $v_{\sigma,\alpha}>0$ so that the corresponding upper limit in time is less than $\eps/8$. Then choose $T_{\sigma,\alpha}\ge1$ so that whenever $|t|\ge T_{\sigma,\alpha}$, the norm of the projected half-line evolution is less than $\eps/4$. For a zero component, any positive speed and the threshold $1$ suffice. By strong convergence in the definition of the wave operators, we may choose $T_+,T_-\ge1$ so that for $t\ge T_+$ and $t\le-T_-$, respectively,
\begin{equation}\label{eq:4-6}
 \norm{\ev u-e^{-\ii tH_D}g^\sigma}<\eps/2 .
\end{equation}
Set
\begin{equation}\label{eq:4-7}
 v=\min_{\sigma,\alpha}v_{\sigma,\alpha},\qquad
 T=\max\bigl\{T_+,T_-,\max_{\sigma,\alpha}T_{\sigma,\alpha}\bigr\}.
\end{equation}
Decreasing the speed can only shrink the range of each projection. For any $|t|\ge T$, take the sign of $t$ as $\sigma$. Since $\norm{\cone}\le1$, we have
\begin{equation}\label{eq:4-8}
\begin{aligned}
 \norm{\cone\ev u}
 &\le \norm{\cone(\ev u-e^{-\ii tH_D}g^\sigma)}
          +\norm{\cone e^{-\ii tH_D}g^\sigma}\\
 &<\eps/2+\sqrt{2(\eps/4)^2}<\eps .
\end{aligned}
\end{equation}
The same estimate holds at every smaller positive speed. This proves~\eqref{slow} on the full line.\hfill\qedsymbol

\Needspace{10\baselineskip}
\begin{lem}\label{lem:upper}
Let $H$ be as in~\eqref{J}--\eqref{eq:1-3}. For every $\varphi\in\ell^2(\Lambda)$ and $p>0$ with $M_p(0)<\infty$, there exists $C_p=C(p,A,\varphi)<\infty$ such that $M_p(\tau)\le C_p|\tau|^p$ whenever $|\tau|\ge1$.
\end{lem}
\noindent\textbf{Proof.}\quad
We first derive a bound valid at every real time. We use $M_p(0)<\infty$ only at the end to ensure that the constant is finite. Fix $p>0$, a final time $\tau\in\R$ and a cutoff $L>0$. Set
\begin{equation}\label{eq:4-14}
 r=1+|\tau|,\qquad W_n=(r+\min\{|n|,L\})^p,\qquad
 F(s)=\sum_{n\in\Lambda} W_n|\varphi_s(n)|^2 .
\end{equation}
Let $W$ denote the corresponding multiplication operator. Its entries satisfy $r^p\le W_n\le(r+L)^p$. When differentiating with respect to the evolution parameter $s$, we keep $r,L$ fixed.

Denote the bases of two adjacent weights in increasing order by $x\le y$. The function $n\mapsto\min\{|n|,L\}$ changes by at most $1$ between adjacent sites, so
$r\le x\le y\le x+1\le2x$. For $0<p\le1$, the derivative of the power function is nonincreasing and hence bounded above by $px^{p-1}$ on this interval. For $p\ge1$, the derivative is at most $p(2x)^{p-1}$. Set $D_p=p\max\{1,2^{p-1}\}$. The mean value theorem implies
\begin{equation}\label{eq:4-15}
 |W_{n+1}-W_n|=y^p-x^p
 \le D_p x^{p-1}(y-x)
 \le\frac{D_p}{r}\min\{W_n,W_{n+1}\}.
\end{equation}

First assume $\varphi\in D(H)$. By the spectral calculus, $\varphi_s\in D(H)$ and its strong derivative is $-\ii H\varphi_s$. Indeed, the difference quotient of the spectral multiplier has modulus at most $|E|$, and $|E|^2$ is integrable with respect to the spectral measure of $\varphi$. Dominated convergence therefore justifies the limit in norm. Since $(b_nW_n\varphi_s(n))_n=W(b_n\varphi_s(n))_n\in\ell^2$, we also have $W\varphi_s\in D(H)$.

For brevity, set $z_n=\varphi_s(n)$. Differentiating the bounded quadratic form $F(s)=\inner{\varphi_s}{W\varphi_s}$ along the evolution, we obtain
\begin{equation}\label{eq:4-16}
 F'(s)=2\operatorname{Re}\inner{\varphi_s}{-\ii W H\varphi_s}
      =2\operatorname{Im}\sum_{n\in\Lambda}W_n\overline{z_n}(H\varphi_s)(n).
\end{equation}
The sum of the absolute values of the diagonal terms is at most
$\norm W\norm{\varphi_s}\norm{(b_n z_n)_n}$, and each term is real. The hopping terms converge absolutely even before we group them, since
\begin{equation}\label{eq:4-17}
 \sum_{n:\,n,n+1\in\Lambda}|z_n z_{n+1}|
 \le\left(\sum_{n\in\Lambda}|z_n|^2\right)^{1/2}
     \left(\sum_{n:\,n,n+1\in\Lambda}|z_{n+1}|^2\right)^{1/2}
 \le\norm{\varphi_s}^2
\end{equation}
and $a_n,W_n$ are bounded. All sums over edges below include only pairs with $n,n+1\in\Lambda$.

The two endpoints of an edge contribute terms involving $\overline{z_n}z_{n+1}$ and its complex conjugate, respectively. Taking imaginary parts, we find
\begin{equation}\label{eq:4-18}
\begin{aligned}
 F'(s)
 &=2\sum_{n:\,n,n+1\in\Lambda}a_n
    \operatorname{Im}\bigl(W_n\overline{z_n}z_{n+1}
                     +W_{n+1}\overline{z_{n+1}}z_n\bigr)\\
 &=2\sum_{n:\,n,n+1\in\Lambda}a_n(W_n-W_{n+1})
              \operatorname{Im}(\overline{z_n}z_{n+1}).
\end{aligned}
\end{equation}
Applying $2|z_n z_{n+1}|\le |z_n|^2+|z_{n+1}|^2$ on each edge, we obtain
\begin{equation}\label{eq:4-19}
\begin{aligned}
 |F'(s)|
 &\le\frac{2AD_p}{r}
       \sum_{n:\,n,n+1\in\Lambda}\min\{W_n,W_{n+1}\}|z_n z_{n+1}|\\
 &\le\frac{AD_p}{r}\sum_{n:\,n,n+1\in\Lambda}
          \bigl(W_n|z_n|^2+W_{n+1}|z_{n+1}|^2\bigr)
 \le\frac{2AD_p}{r}F(s).
\end{aligned}
\end{equation}
The last inequality uses the fact that each site belongs to at most two edges. The endpoint of the half-line is counted once.

If $\tau>0$, apply Gronwall's inequality on $[0,\tau]$ to $F(s)$. If $\tau<0$, then for $0\le s\le|\tau|$,
\begin{equation}\label{eq:4-20}
 \frac{\dd}{\dd s}F(-s)=-F'(-s)\le\frac{2AD_p}{r}F(-s),
\end{equation}
so Gronwall's inequality applies to $F(-s)$. The case $\tau=0$ is immediate. In all three cases,
\begin{equation}\label{eq:4-21}
 F(\tau)\le e^{2AD_p|\tau|/r} F(0)\le e^{2AD_p}F(0).
\end{equation}
With $L,\tau$ fixed, we compare the initial state with a second state $\psi$. Unitarity and the Cauchy--Schwarz inequality imply
\begin{equation}\label{eq:4-22}
 \bigl|\inner{\varphi_s}{W\varphi_s}-\inner{\psi_s}{W\psi_s}\bigr|
 \le \norm W\,\norm{\varphi-\psi}\bigl(\norm{\varphi}+\norm\psi\bigr).
\end{equation}
We use this estimate at the two times $s=0,\tau$. Approximating an arbitrary initial state in $\ell^2$ by finitely supported vectors extends the truncated estimate to every $\varphi\in\ell^2(\Lambda)$.

Fix $\tau$ and let $L\uparrow\infty$. Each summand is nonnegative and increases monotonically, so by monotone convergence,
\begin{equation}\label{eq:4-23}
 \sum_{n\in\Lambda}(r+|n|)^p|\varphi_\tau(n)|^2
 \le e^{2AD_p}\sum_{n\in\Lambda}(r+|n|)^p|\varphi(n)|^2 .
\end{equation}
For $x,y\ge0$, we have
\begin{equation}\label{eq:4-24}
 (x+y)^p\le \max\{1,2^{p-1}\}(x^p+y^p).
\end{equation}
If $0<p\le1$ and $x+y>0$, raising $x/(x+y)$ and $y/(x+y)$ to the power $p$ cannot decrease either fraction, so the sum of their powers is at least $1$. For $p\ge1$, apply convexity at $(x+y)/2$. The case $x=y=0$ is immediate. Combining this inequality with $|n|^p\le(r+|n|)^p$, we obtain
\begin{equation}\label{eq:4-25}
 M_p(\tau)\le e^{2AD_p}\max\{1,2^{p-1}\}
     \bigl((1+|\tau|)^p\norm\varphi^2+M_p(0)\bigr).
\end{equation}
If $M_p(0)<\infty$ and $|\tau|\ge1$, the inequalities $1+|\tau|\le2|\tau|$ and $1\le|\tau|^p$ imply
\begin{equation}\label{eq:4-26}
 M_p(\tau)\le C_p|\tau|^p,\qquad
 C_p=e^{2AD_p}\max\{1,2^{p-1}\}
           \bigl(2^p\norm\varphi^2+M_p(0)\bigr).
\end{equation}
The constant $C_p$ depends only on $p,A,\varphi$.\hfill\qedsymbol

\Needspace{10\baselineskip}
\hypertarget{mixedstate}{}
\noindent\textbf{Proof of Theorem~\ref{main}.}\quad
We now pass from the absolutely continuous component to the full state. Set $u=\rhoac\varphi$ and $u_t=\ev u$. Since $\rhoac$ is an orthogonal projection and the evolution is unitary,
\begin{equation}\label{eq:4-9}
 \inner{u_t}{\varphi_t}=\inner{u}{\varphi}=\norm u^2=q,\qquad
 \norm{u_t}=\sqrt q,\qquad \norm{\varphi_t}=\norm\varphi .
\end{equation}
Split the inner product using the complementary spatial projections. Their ranges are orthogonal, so the cross terms vanish and
\begin{equation}\label{eq:4-10}
\begin{aligned}
 q&=\left|\inner{\cone u_t}{\cone\varphi_t}
      +\inner{(1-\cone)u_t}{(1-\cone)\varphi_t}\right|\\
 &\le \norm{\cone u_t}\norm\varphi+\sqrt q\,\norm{(1-\cone)\varphi_t}.
\end{aligned}
\end{equation}
This argument requires no orthogonality between the absolutely continuous and singular components after spatial truncation.

Fix $0<\eta<q$. Since $q-\sqrt{q\eta}>0$, the limit~\eqref{slow} in Lemma~\ref{lem:slow} ensures that some $v>0$ satisfies
\begin{equation}\label{eq:4-11}
 \limsup_{|t|\to\infty}\norm{\cone u_t}
 <\frac{q-\sqrt{q\eta}}{2\norm\varphi}.
\end{equation}
Then choose $T\ge1$ so that for all $|t|\ge T$,
$\norm{\cone u_t}\norm\varphi<q-\sqrt{q\eta}$. Substituting this bound into the inner product estimate, we obtain
\begin{equation}\label{eq:4-12}
 \sqrt q\,\norm{(1-\cone)\varphi_t}
 \ge q-\norm{\cone u_t}\norm\varphi>\sqrt{q\eta}.
\end{equation}
Dividing by $\sqrt q$ and squaring proves~\eqref{out}. The choice of $v,T$ is independent of $p$. For every $p>0$,
\begin{equation}\label{eq:4-13}
 M_p(t)\ge\sum_{|n|>v|t|}|n|^p|\varphi_t(n)|^2
 \ge v^p|t|^p\sum_{|n|>v|t|}|\varphi_t(n)|^2
 \ge\eta v^p|t|^p .
\end{equation}
This proves the lower bound in~\eqref{both}.
If $M_p(0)<\infty$, Lemma~\ref{lem:upper} supplies the upper bound~\eqref{eq:4-26} with $\tau=t$. Since we chose $T\ge1$ in the proof of~\eqref{out}, both estimates hold for all $|t|\ge T$ with the same $v,T$. This proves~\eqref{both}.\hfill\qedsymbol

\Needspace{6\baselineskip}
\noindent\textbf{Proof of Corollary~\ref{df}.}\quad
The full-line operator with $a_n=1$ and a bounded real potential satisfies the hypotheses of Theorem~\ref{main}. Fix $0<\eta<q$. We prove the assertion under the condition $M_p(0)<\infty$ for an arbitrary order $p>0$. For $t>\max\{1,T\}$, it follows from~\eqref{both} that
\begin{equation}\label{eq:4-27}
 \eta v^pt^p\le 1+M_p(t)\le (1+C_p)t^p .
\end{equation}
Taking logarithms and dividing by $p\log t>0$, we obtain
\begin{equation}\label{eq:4-28}
 1+\frac{\log(\eta v^p)}{p\log t}
 \le\frac{\log(1+M_p(t))}{p\log t}
 \le1+\frac{\log(1+C_p)}{p\log t}.
\end{equation}
As $t\to+\infty$, both outer terms tend to $1$, so the middle quotient converges to $1$. Its lower limit is $\beta^-_\varphi(p)$, as asserted.\hfill\qedsymbol

\Needspace{6\baselineskip}
\begin{remark}\label{rem:velocity}
Suppose that $H$ has purely absolutely continuous spectrum. For every nonzero $\varphi\in D(X)$, we have $q=\norm\varphi^2>0$. The upper bound ensures that $\varphi_t\in D(X)$. In~\eqref{both}, we set $p=2$ and take square roots to obtain
\begin{equation}\label{eq:4-29}
 \sqrt\eta\,v|t|\le\norm{X\ev\varphi}\le\sqrt{C_2}\,|t|
 \qquad(|t|\ge T).
\end{equation}
By unitarity, $\norm{e^{\ii tH}X\ev\varphi}=\norm{X\ev\varphi}$. This proves the large-time norm growth assertion for the one-dimensional discrete model in Damanik, Malinovitch and Young~\cite[Definition 2.1 and Open Question 4]{DMY}. Strong ballistic transport also requires $t^{-1}e^{\ii tH}X\ev\varphi$ to converge in norm to a nonzero vector as $t\to+\infty$.
\end{remark}

\clearpage\phantomsection

\end{document}